\documentclass[amscd,amssymb,verbatim,12pt]{amsart}
\usepackage{amssymb,latexsym, amsmath, amscd, array, graphicx, relsize}
\usepackage[all]{xy}
\usepackage{tikz-cd}
\swapnumbers \numberwithin{equation}{section}

\theoremstyle{break}

\newtheorem{thm}{Theorem}[section]

\newtheorem{lemma}[thm]{Lemma}

\newtheorem{prop}[thm]{Proposition}
\newtheorem{cor}[thm]{Corollary}

\newtheoremstyle{break}
   {9pt}
   {9pt}
   {\rmfamily}
   {}
   {\bfseries}
   {.}
   {\newline}
{}

\theoremstyle{definition}
\newtheorem{defn}[thm]{Definition}

\newtheorem{rem}[thm]{Remark}

\newtheorem{question}[thm]{Question}

 \newcommand{\Wi}{\widetilde}

\DeclareMathOperator{\Int}{{\rm Int}}

\def\Im{\protect\operatorname{Im}}

\def\Int{\protect\operatorname{Int}}

\def\C{{\mathbb C}}
\def\Z{{\mathbb Z}}

\def\1{\hbox{\rm\rlap {1}\hskip.03in{\rom I}}}
\def\Bbbone{{\rm1\mathchoice{\kern-0.25em}{\kern-0.25em}
{\kern-0.2em}{\kern-0.2em}I}}

\long\def\forget#1\forgotten{} %

\newcommand\ver[1]{\marginpar{\tiny Changed in Ver \VER}}

\newcommand{\mc}{ \text {mc}}

\newcounter{notecounter}

\date{\today}

\begin{document}

\title[On large and small manifolds]{On manifolds with macroscopically large and small universal covers}

\author[A.~Dranishnikov]{Alexander  Dranishnikov}

\address{Alexander N. Dranishnikov, Department of Mathematics, University
of Florida, 358 Little Hall, Gainesville, FL 32611-8105, USA}
\email{dranish@ufl.edu}

\subjclass[2020]
{Primary 53C23,
\ Secondary 57N65.}

\keywords{}

\begin{abstract}
The notion of macroscopic largeness of universal covers of manifolds was introduced in connection with obstructions to positive scalar curvature. More than a dozen notions of largeness have been introduced by Gromov, Gromov-Lawson, and others. In the first part of this paper, we survey the relationships among these notions, establish several new comparison results, and discuss counterexamples to the reverse implications.

An important class of manifolds with macroscopically small universal covers consists of inessential manifolds. Gromov asked whether every inessential manifold is strongly inessential, a question answered negatively by an example of D. Bolotov. In the second part of the paper, we construct Bolotov-type manifolds with a broad class of fundamental groups and investigate the resulting obstructions to positive scalar curvature. We also examine the possibility of extending this construction to circle bundles over non-spin $ Spin^c$ manifolds.
\end{abstract}


  \keywords{enlargeable manifolds, macroscopic dimension, positive scalar curvature, spin manifold, $Spin^c$  manifold}

\maketitle

\section {Introduction}
 
In 1979, Richard Schoen and Shing-Tung Yau proved that the $n$-torus $T^n$, for $n\le 7$, does not admit a Riemannian metric with positive scalar curvature~\cite{SY2}. Then in 1980,
Mikhail Gromov and H. Blaine Lawson proved that no torus $T^n$ has a positive scalar curvature metric~\cite{GL1}.

Gromov and Lawson used the spin Dirac operator method.  On a closed spin manifold, the Schrödinger–Lichnerowicz formula implies that the Dirac operator is invertible in the presence of positive scalar curvature~\cite{LM},\cite{Schr},\cite{Li}. The invertibility implies that the index of the operator is zero.
Thus, a non-zero index of the Dirac operator on a spin manifold is an obstruction to the existence of a  metric of positive scalar curvature.

Gromov and Lawson applied the Dirac operator method to the class of manifolds with "large" universal covers. 
Since the universal cover of manifolds with a positive scalar curvature metric have macroscopic dimensional deficiency, they are "small" in a large-scale sense.
Thus, it is unlikely that manifolds with large universal covers can carry metrics of positive scalar curvature (PSC). There are many different definitions of large manifolds, mostly introduced by Gromov and Gromov--Lawson for which they proved the nonexistence of PSC metric~\cite{GL1}.
Then Rosenberg connected the index of spin manifolds with the assembly map by introducing his index~\cite{R1} 
$$\alpha:\Omega^{spin}(B\pi_1(M))\to KO_n(C^*_{\max}(\pi_1(M^n)))$$ which factors through the KO-theory assembly map $$A:KO_*(B\pi_1(M))\to KO_*(C^*_{\max}(\pi_1(M^n))).$$
He proved that  a PSC metric on $M$ implies the equality $A(u_*[M]_{KO})=0$ where $u:M\to B\pi_1(M)$ is a classifying map.

In view of Rosenberg's theorem, in some cases, besides the spin assumption, the non-existence of a PSC metric was proven under the assumption of the Novikov-type conjectures. 

In the first part of the paper, we survey the relations among more than a dozen definitions of large manifolds. We list all known cases of equivalence and non-equivalence and
some new comparison results. Most of the non-equivalence results originated from questions posed by Gromov. 

\

Generally,  spin manifolds and manifolds with spin universal covers do not admit metrics of positive scalar curvature if their universal covers are sufficiently large.
What if the universal cover $\Wi M$ of a manifold  $M$ is small in one of the senses presented in this paper, is it still possible that $M$  does not admit a positive scalar curvature metric?
In other words, can  $\Wi M$ be small and the Rosenberg index $\alpha([M])\ne 0$? Are there spin manifolds $M$ with small $\Wi M$ but not sufficiently small in 
geometric or topological terms such that one can establish the nonexistence of PSC metric without computing the Rosenberg index?

In the second part of the paper we introduce a class of such manifolds. We call them {\em Bolotov's manifolds}.
The terminology is motivated by the following construction.

\subsection{Gromov's macroscopic dimension conjecture}
Gromov observed that the universal cover of a closed manifold with positive scalar curvature has dimension deficiency on a large scale. 
He expressed this deficiency in terms of the macroscopic dimension, introduced in~\cite{G2}.

{\bf Gromov's Conjecture.} {\it The macroscopic dimension of the universal cover $\Wi M$ of  a closed  positive scalar curvature  $n$-manifold $M$ satisfies the inequality $\dim_{mc}\Wi M\leq n-2$ for the metric on $\Wi M$ lifted from $M$}.

Gromov defined the {\em macroscopic dimension} $\dim_{\mc} X $ of a
metric space $X$ as the minimal number $k$ such that
there exists a uniformly cobounded proper map $f:X\to K$ to a $k$-dimensional simplicial complex. A map of a metric space $f:X\to Y$ is {\em uniformly cobounded} if there is a uniform upper bound on the diameter of preimages $f^{-1}(y)$, $y\in Y$.

We note that even a weaker version of Gromov's Conjecture, namely the inequality $\dim_{mc}\Wi M\leq n-1$, for positive scalar curvature manifolds appears to be out of reach. Indeed, it implies the famous Gromov-Lawson Conjecture: {\em A closed aspherical manifold cannot carry a metric of positive scalar curvature}.

There are some results toward Gromov's conjecture for spin manifolds, in particular when the fundamental group of a manifold is a duality group satisfying the Strong Novikov conjecture~\cite{BD1},~\cite{Dr3}. 

\subsection{Essential manifolds}
Gromov defined {\em essential manifolds} $M$ as those for which a classifying map $u:M\to B\Gamma$ of the universal cover $\Wi M$ cannot be deformed to the $(n-1)$-skeleton $B\Gamma^{(n-1)}$ where $n=\dim M$. If a manifold is not essential, it is called {\em inessential}.

Clearly, lifting  a classifying map $u:M^n\to B\Gamma^{(n-1)}$ of an inessential manifold to the universal cover yields that $\dim_{mc}\Wi M<n$.

We recall that the essentiality of a manifold can be characterized as follows~\cite{Ba} (see also~\cite{BD1}, Proposition 3.2). 
\begin{thm}\label{ref} Let $M$ be a closed oriented $n$-manifold. 
Then the following are equivalent:

1. $M$ is essential;

2. $(u_M)_*([M])\ne 0$ in $H_n(B\Gamma)$ where $[M]$ is the fundamental class of $M$ and $\Gamma=\pi_1(M)$.  
\end{thm}
For an abelian group $G$ we call a closed orientable  $n$-manifold $M$ {\em $G$-essential} if  $(u_M)_*([M])\ne 0$ in $H_n(B\Gamma;G)$.

Suppose that a closed $n$-manifold $M$ is orientable with respect to a generalized homology theory $E$. We call the manifold $M$ to be {\em  $E$-essential} if
it is $E$-orientable and  $u_*([M]_E)\ne 0$ where $[M]_E\in H_n(M;E)$
is the $E$-fundamental class. Note that spin manifolds are $KO$ and $ko$-orientable where $KO$ denotes the spectrum for real K-theory and
$ko$ its connective cover. One of the main corollaries of the Rosenberg index theorem~\cite{R1} can be reformulated as follows:
\begin{thm}\label{Ros}
Suppose that the fundamental group $\Gamma$ of a spin manifold $M$ with positive scalar curvature satisfies the Strong Novikov Conjecture. Then $M$ is $KO$-inessential.
\end{thm}

We call the universal cover
$\Wi M$ of a closed $n$-manifold {\em md-large}, if $\dim_{mc}\Wi M=n$. 

\

\subsection{Strongly inessential manifolds}

We call an $n$-manifold {\em strongly inessential} if a classifying map of its universal covering $u:M\to B\Gamma$ can be deformed to the $(n-2)$-skeleton.
Taking a lift of $u$  to the universal covers yields a map $\Wi u:\Wi M\to E\Gamma^{(n-2)}$, which demonstrates the inequality $\dim_{mc}\Wi M\le n-2$. Thus, the following conjecture implies  Gromov's conjecture.

{\bf Strong Gromov's Conjecture.} {\it  A closed  positive scalar curvature  manifold $M$  with torsion free fundamental group has a strongly inessential finite cover.}

We say that a group $\Gamma$ satisfies the Strong Gromov's Conjecture if every manifold with positive scalar curvature and fundamental group $\Gamma$ has a strongly inessential finite cover.
Some recent progress on the Strong Gromov conjecture for spin manifolds was made in~\cite{Dr2},\cite{DH}.

In the case when the universal cover of $M$ is small, for example when $M$ is inessential, does it follow that $M$ is strongly inessential? It was a question of Gromov~\cite{G2}. In~\cite{BD2} we proved that this is the case when the universal cover $\Wi M$ is non-spin. For the spin case, Dmitri Bolotov constructed a counterexample of a manifold with the fundamental group $\mathbb Z\ast\mathbb Z^3$~\cite{Bo2}.

\

In the second part, we construct Bolotov-type examples for a large class of fundamental groups. We show that Bolotov's manifolds have a small universal cover
and still do not admit metrics of positive scalar curvature provided their fundamental group satisfies the Strong Gromov Conjecture.

Finally, we investigate whether our construction of Bolotov-type manifolds can provide an obstruction to the existence of PSC metrics on Spin\(^{c}\) manifolds satisfying the Strong Gromov Conjecture.
It turns out that the idea is not very promising, since it does not work for connected sums $\C P^n\# W$ of complex projective spaces and aspherical manifolds when $n$ is even.

\section{Zoo of large manifolds}

\subsection{Hyperspherical and Hypereuclidean manifolds}
Gromov calls an open $n$-dimensional Riemannian manifold {\em hypereuclidean} if there is a proper Lipschitz degree one map onto the Euclidean space $f:X\to\mathbb R^n$.
A manifold $X$ is called {\em rationally hypereuclidean} if there is a proper Lipschitz non-zero degree map $f:X\to\mathbb R^n$.
We denote the class of hypereuclidean manifolds as $HE(\mathbb Z)$ and the class of rationally hypereuclidean manifolds as $HE(\mathbb Q)$.

A map $f:X\to Y$ of a locally compact space to a compact space is called {\em almost proper} if it is constant outside a compact set.
An open Riemannian $n$-manifold $X$ is called {\em hyperspherical} if for every $\epsilon>0$ there is an almost proper $\epsilon$-Lipschitz map of degree one onto the unit $n$-sphere
$f:X\to S^n$. It is called {\em rationally hyperspherical} if for every $\epsilon>0$ there is an almost proper $\epsilon$-Lipschitz map of non-zero degree onto the unit $n$-sphere.
We denote the class of hyperspherical manifolds as $HS(\mathbb Z)$ and the class of rationally hyperspherical manifolds as $HS(\mathbb Q)$.
\begin{prop}
The following implications follow from the definitions.
\[
\begin{tikzcd}
 &\fbox{HE($\mathbb Z$)}\hspace*{20pt} \Rightarrow&\fbox{HS($\mathbb Z$)} \\
 &\hspace*{-25pt}\Downarrow & \Downarrow\\
 &\fbox{HE($\mathbb Q$)}\hspace*{20pt} \Rightarrow&\fbox{HS($\mathbb Q$)} \\
\end{tikzcd}
\]
\end{prop}

\subsection{Macroscopic dimension}
A metric space is called {\em proper} if every closed ball is compact.
Let $X$ be a proper metric space, Gromov defined the macroscopic dimension $\dim_{\mc} X $ of $X$
to be the minimal number $k$ such that there exists a uniformly cobounded proper map $f:X\to K$ to a $k$-dimensional simplicial complex~\cite{G2}. 

There is a refinement $\dim_{MC}$ of Gromov's macroscopic dimension. A metric space $X$ has $\dim_{MC}X\le k$ if there exists a uniformly cobounded proper Lipschitz map $f:X\to K$ to a $k$-dimensional simplicial complex given the uniform metric~\cite{Dr1}. For proper metric spaces, always $\dim_{\mc} X \le \dim_{MC}X$ and the inequality can be strict even for the universal cover of a closed manifold~\cite{Dr1}.

An $n$-manifold $X$ with a proper metric is called macroscopic dimension large, briefly {\em md-large} if $\dim_{mc}X=n$.
It is called {\em MD-large} if $\dim_{MC}X=n$.

\

Let $\pi$ be a finitely generated group and let $p:E\pi\to B\pi$ be the universal cover of a classifying CW complex of $\pi$.
We define the locally finite integral homology of $\pi$ as
$$
H^{lf}_n(\pi)=\lim_\to \{H^{lf}_n(p^{-1}(C))\mid C\subset_{comp} B\pi\}.
$$
We note that in the case of finite $B\pi$ we have $H^{lf}_*(\pi)=H^{lf}_*(E\pi)$ the standard locally finite homology groups.
The following theorem was proven in~\cite{Dr2} for groups with finite $B\pi$. It was mentioned there that for general $\pi$ one has to consider the above direct limits.
\begin{thm}\label{small}
For a closed oriented $n$-manifold $M$  the following are equivalent:

1. $\dim_{mc}\Wi M=n$;

2. $\Wi u_*([\Wi M])\ne 0$ in $H^{lf}_n(\pi;\mathbb Z)$ where $[\Wi M]\in H^{lf}_n(\Wi M;\mathbb Z)$ is the fundamental class of $\Wi M$
and $\Wi u:\Wi M\to E\pi$ is a lift of the map $u:M\to B\pi$ 
classifying the universal cover of $M$. 
\end{thm}

Since we consider groups $\pi$ with countable complexes $B\pi$ we can use the telescope construction to represent $B\pi$ by a locally finite complex.
We fix a proper metric on $B\pi$ and lift it to a proper metric on $E\pi$.
This metric is used in the following proposition, which can be extracted from~\cite {Dr1}, Proposition 3.1 (see Proposition 2.4 in~\cite{Dr3}). 
\begin{prop}\label{deform} 
For a finite complex $M$ the following conditions are equivalent for any $n\in\mathbb N$:

(1) $\dim_{mc}\Wi M<n$.

(2) A lift $\Wi f:\Wi M\to E\pi$ to the universal coverings of a map $f:M\to B\pi$ that induces an 
isomorphism of the fundamental groups
can be deformed to the $(n-1)$-dimensional skeleton $E\pi^{(n-1)}$ of $E\pi$ by a bounded homotopy.
\end{prop}

\subsection{Kuratowski embedding}
Let $X$ be a locally compact space supplied with a geodesic metric
and let $x_0\in X$. The Kuratowski embedding is an isometric embedding $i_X:X\to
L^{\infty}X$ to the space of bounded continuous functions on $X$
defined by the formula $$i_X(x)(y)=d(y,x)-d(y,x_0).$$ 

\begin{prop}\label{map to Kurat}
Let $f:X\to K$ be a uniformly cobounded proper map to an $n$-dimensional simplicial complex.
Then there is a map $g:K\to L^\infty X$ such that $\|gf-1\|_\infty\le b$ for some $b<\infty$.
\end{prop}
\begin{proof} Let $c$ be an upper bound on diameters of $f^{-1}(y)$. Since $f$ is proper, for every $y\in f(X)$ there is a neighborhood $U_y\subset K$ with $diam(f^{-1}(U_y))<2c$.

By subdividing $K$, we can ensure that the diameters of $f^{-1}(\Delta)$ for all simplices $\Delta$ in $K$ are uniformly bounded above by some $b<\infty$. We may assume that $K^{(0)}\subset f(X)$.
We  define $g_0(v)\in f^{-1}(v)$ for $v\in K^{(0)}$ and extend the map $g_0:K^{(0)}\to L^\infty X$  linearly on each simplex. If $f(x)\in\Delta=[v_0,\dots,v_n]$, $f(x)=\sum_i t_iv_i$, then $gf(x)=\sum_it_ig(v_i)$. Then by the triangle inequality
we obtain $$\|gf(x)-x\|_\infty= \|\sum_it_i(g(v_i))-x\|_\infty\le \sum_it_i\|g(v_i)-x\|_\infty\le b$$
\end{proof}

\subsection{Cohomological macroscopic dimension}
Let $A\subset X$ and $b>0$. Let 
$A_b=N_b^{\infty}(A)$ denote the open $b$-neighborhood of $A$ in
$L^{\infty}X$.  
Let $i_A^b: A\to L^{\infty}X$ denote the inclusion and let by $i_A^Y:A\to Y$ denote the inclusion for  $A\subset Y\subset X$.
We call an element $\alpha\in H^k(A;G)$ {\em $b$-large} if $\alpha=(i_A^b)^*(\beta)$ for some $\beta\in H^k(A_b;G)$. Suppose that the image of $\alpha$ is a nonzero 
element $\bar\alpha\in H^{k+1}(Y,A;G)$ of $ \alpha$. Then we call $\bar\alpha$ $b$-large as well, since it comes from $\bar\beta\in H^{k+1}(Y_b,A_b)$.

We reformulate the definition from~\cite{Dr0} as follows.
\begin{defn}
{\em The cohomological macroscopic dimension} of a proper metric space $X$
with respect to a coefficient group $G$, $\dim^G_{\mc}X$, is the
maximal $n$ such that for any $b>0$, there is a compact pair $(Y,A)$ in $X$ and
a $b$-large element $\alpha\in H^{n-1}(A;G)$ that generates a nontrivial class in $H^n(Y,A;G)$. Thus,
$$\dim_{mc}^G=\max\{n\mid\forall b\ \exists\ (Y,A)\ \text{with}\ \Im(i^b_A)^*\setminus\Im(i_A^Y)^*\ne\emptyset\ \text{in}\ H^{n-1}(A;G)\}.$$
\end{defn}
\begin{prop}\label{G-ineq}
For proper metric spaces for any $G$,
$$
\dim_{mc}^GX\le\dim_{mc}X.
$$
\end{prop}
\begin{proof}
Suppose that $\dim_{mc}X\le n$ and let $f:X\to K$ be a proper uniformly cobounded map to an $n$-dimensional simplicial complex. By Proposition~\ref{map to Kurat}  there is a map $g:K\to L^\infty X$
such that the distance between $gf$ and the identity $1_X$ is bounded from above by $b$.  Then for every $A\subset X$ the inclusion $i^X_A$ is homotopic to $gf|_A$ in $A_b$ via the straightline homotopy. Suppose that $\dim_{mc}^GX=m>n$.
Suppose that there is  a $b$-large $\alpha\in H^{m-1}(A;G)$ that defines a nonzero element $\bar\alpha\in H^m(Y,A;G)$ for $m>n$. But $\bar\alpha=0$, since the inclusion
$(Y,A)\to (Y_b,A_b)$ is homotopic to the map $gf|_Y:(Y,A)\to (Y_b,A_b)$ which induces a zero homomorphism of $m$-cohomology because it factors through
an $n$-dimensional space. Hence, $m\le n$.
\end{proof}

\begin{question}\label{Q1}
Can the inequality $\dim_{mc}^{\mathbb Z}X\le\dim_{mc}X$ in Proposition~\ref{G-ineq} be strict for the universal cover $X=\Wi M$ equipped with the lifted from $M$ metric?
\end{question}

\begin{rem}
Perhaps the most interesting case of Question~\ref{Q1} is whether $md$-large =$md_\mathbb Z$-large for the universal covers of closed manifolds. 
Even in the case of finite $B\pi$ where $X=\Wi M$ and $\pi=\pi_1(M)$, the question is not trivial, since it can be reduced to an open problem whether the homology group
$H_n^{lf}(E\pi)$ can contain a $p$-divisible torsion subgroup $\mathbb Z_{p^\infty}=\lim_\to\mathbb Z/p^k $.
\end{rem}
\begin{defn}
We call the universal cover $\Wi M$ of a closed $n$-manifold {\em $md_G$-large} if $\dim^G_{mc}\Wi M=n$. 
\end{defn}

\subsection{Filling radius}
The locally finite homology groups $H^{lf}_n(X;G)$ are defined by  infinite singular chains $\sum_ig_i\sigma_i$,  $g_i\in G$ and $\sigma_i:\Delta^n\to X$ such that every point $x\in X$ has a neighborhood which intersects finitely many sets $\sigma_i(\Delta^n)$. This homology theory works well for locally compact spaces and proper maps.
In fact for locally compact $X$, the group $H^{lf}_n(X;G)$ equals
the Steenrod homology group $H^{st}_n(\alpha X;G)$ of the one-point compactification. 

For general metric spaces $X$, more natural are the metrically locally finite homology groups. The metrically locally finite homology groups $H^{mlf}_n(X;G)$ are defined by  infinite singular chains $\sum_ig_i\sigma_i$,  $g_i\in G$ and $\sigma_i:\Delta^n\to X$ such that every ball $B(x,r)$ in $X$ intersects finitely many sets $\sigma_i(\Delta^n)$. For proper metric spaces $H^{mlf}_n(X;G)=H^{lf}_n(X;G)$.  We recall that a map between metric spaces $f:X\to Y$ is metrically proper if the preimage of a bounded set is bounded.
Metrically locally finite homology is functorial with respect to continuous metrically proper maps.

The following definition is motivated by Gromov~\cite{G1}.
\begin{defn}  Using the Kuratowski embedding, we define the filling radius  of a complete Riemannian $n$-manifold $X$ as
$$
\operatorname{FillRad}_G(X)=
\inf\{r>0\mid
(i_X)_*([X]_G)=0\in H_n^{mlf}(X_r;G)\}.
$$
Thus, $X$ has an infinite $G$-filling radius if for any $b<\infty$ the inclusion $i_X:X\to X_b$ to the $b$-neighborhood for the Kuratowski embedding does not kill the fundamental class $[X]_G\in H^{lf}_n(X;G)$ in $H^{mlf}_n(X_b;G)$. 
\end{defn}  
\begin{rem}
Historically, the definition of filling radius for open manifolds used locally finite homology $H^{lf}_*$~\cite{G1},\cite{Ca},\cite{BH}. We note that
in the case of the standard locally finite homology, every open complete Riemannian manifold would have zero filling radius. This follows from the fact that for the half-line there is an embedding $\phi_r:\mathbb R_+\to B(0,r)\subset L^\infty X$  into the $r$-ball for any $r>0$ as a closed subset. Then for any $b>0$ there is a proper extension $j:X\times\mathbb R_+\to X_b$ of the inclusion $i_X:X\times\{0\}\to L^\infty X$ defined by the formula $j(x,t)=i_X(x)+\phi_b(t)$. 
Since the inclusion homomorphism $H^{lf}_n(X)\to H^{lf}_n(X\times\mathbb R_+)$ is trivial, we obtain that the homomorphism $H^{lf}_n(X)\to H^{lf}_n(X_b)$
is trivial for any $b>0$. 
\end{rem}

\

Let $R$ be a ring with unit. An orientable manifold $M$ is $R$-orientable with the fundamental class $[M]_R=[M]\otimes 1$.
\begin{prop}\label{coefficients}
If an oriented manifold $X$ has an infinite $R$-filling radius, it has an infinite $\mathbb Z$-filling radius.
\end{prop}
\begin{proof}
The horizontal natural homomorphisms exist on the chain level in the following commutative diagram
$$
\begin{CD}
H^{lf}_n(X)\otimes R @>j>> H^{lf}_n(X;R)\\
@Vi_*\otimes 1VV @V(i_R)_*VV\\
H^{mlf}_n(X_b)\otimes R @>j>> H^{mlf}_nX_b;R)\\
\end{CD}
$$
implies if $(i_R)_*([X]_R)\ne 0$, then $i_*([X])\ne 0$.
\end{proof}
\begin{prop}\label{Z-fill}
Manifolds with infinite filling radius over $\mathbb Z$ are md-large.
\end{prop}
\begin{proof}
Let $X$ be an $n$-manifold and
suppose that $\dim_{mc}X=k< n$ and let $f:X\to K$ be a uniformly cobounded proper map to a $k$-dimensional complex. By Proposition~\ref{map to Kurat} there is a map $g:K\to L^\infty X$ such that $\|gf-1_X\|\le b$ for some $b$. The map $g$ and $1_X$ linearly extend to a map $h:M_{f}\to L^\infty X$ of the mapping cylinder.
Since the fundamental class $[X]$ is killed by $f$, it is killed by the inclusion $X\to M_{f}$. Then the filling radius of $X$ does not exceed $b<\infty$.
\end{proof}
\begin{prop}\label{md=filling}
Let $R$ be a ring with unit.  An open connected  $R$-oriented  $md_R$-large manifold $X$  has infinite $R$-filling radius.
\end{prop}
\begin{proof} Let $n=\dim X$. 
Since $\dim^R_{mc}X=n$ and $X$ is a $R$-oriented manifold, for every
$b>0$, there is a bounded open connected set $U\subset X$ such that  the generator in $R=H^n(\bar U,\partial U;R)$ is $3b$-large. 
Suppose that
$a\in H^n(\bar X_b, (X\setminus U)_b;R)\cong H^n(\bar U_{3b}, (\partial U)-{3b};R)$
restricts to a compactly supported cohomology class on $X$ that pairs nontrivially with $[X]_R$.
Here we use $3b$ instead of $b$, since we don't assume that the metric on $X$ is geodesic.

Since $U$ has compact closure, $U_{3b}$ is bounded. The cohomology class $a$ can be evaluated on metrically locally finite chains, since only finitely many simplices of such a chain meet $U_{3b}$. By naturality,
$$
\left\langle a,(i_X)_*[X]_R\right\rangle
=
\left\langle i_X^*a,[X]_R\right\rangle
\ne0.
$$
It follows that
$
(i_X)_*[X]_R\ne0$ in $H_n^{mlf}(X_b;R)$.

Since this holds for every $b>0$, the filling radius is infinite.
\end{proof}

\subsection{Coarse homology}

The coarse homology groups $HX_*(Y)$ of a metric space $Y$ were defined by  Roe~\cite{Ro2},\cite{Ro4} by means of an anti-\v Cech approximation of $Y$.
An anti-\v Cech approximation of a metric space $Y$ is a sequence of uniformly bounded locally finite open covers of $Y$ with finite multiplicity
$$\mathcal U_1\prec \mathcal U_2\prec \mathcal U_3\prec\dots$$
such that  for every $i$ the diameter of elements of $\mathcal U_i$ is less than the Lebesgue number of $\mathcal U_{i+1}$,
$$mesh(\mathcal U_i)< Leb(\mathcal U_{i+1}),\ \ \lim_{i\to \infty} Leb(\mathcal U_i)=\infty.$$ Then the refinement $\mathcal U_i\prec\mathcal U_{i+1}$ defines the simplicial
map $p_i:N(\mathcal U_i)\to N(\mathcal U_{i+1})$ of the nerves. The coarse homology of $Y$ is defined as the direct limit
of homology groups of the nerves:
$$
HX_k(Y)=\lim_{\rightarrow} \{H_k^{lf}(N(\mathcal U_i)),(p_i)_*\}.
$$
Let $q^i:Y\to N(\mathcal U_i)$ be the projection to the nerve defined by a partition of unity on $Y$ subordinate to $\mathcal U_i$.
For a metric CW complex $Y$ it induces the homomorphism $q^1_*:H_*^{lf}(Y)\to H^{lf}(N(\mathcal U_1))$ which defines  a natural homomorphism $c_Y:H^{lf}_*(Y)\to HX_*(Y)$ called {\em  a coarsening homomorphism} (see~\cite{HR}). 
The coarse homology groups are invariant under coarse equivalence and, in particular, under quasi-isometries. Thus, for a closed manifold $M$ with $\pi_1(M)=\pi$
there is a natural isomorphism $ HX_*(\pi)\to HX_*(\Wi M)$. 

In~\cite{BH} the hyperspherical manifolds were characterized in terms of coarse homology as follows. The balloon space $B^n$ is defined as $\mathbb R_+$ with $n$-dimensional spheres $S^n_i$ of radius $i$ attached to $i\in\mathbb N\subset\mathbb R_+$.
\begin{prop}\label{HKRS}~\cite{HKRS,BH}
A complete Riemannian manifold $V$ is $\mathbb Q$-hyperspherical if and only if there exists a proper Lipschitz map $f:V\to B^n$ such that
$f_*[V]\ne 0$ in $HX_n(B^n;\mathbb Q)$.
\end{prop}

\subsection{Macroscopically large manifolds}
G. Gong and G. Yu introduced the notion of a macroscopically large manifold~\cite{GY},\cite{NY}.
They considered only the rational version. We consider it with respect to a general ring, in particular, both the integral and rational versions:

\begin{defn} Let $R$ be a ring with unit, the universal covering $\Wi M$ of a closed manifold $M$ with the lifted metric is called {\em $R$-macroscopically large} if $c_{\Wi M}([\Wi M]_R)\ne 0$ in $HX_*(\pi;R)$. 
\end{defn}
We recall that a metric space has a bounded geometry if for every $\epsilon>0$ and  $R<\infty$ there is a uniform upper bound  for the maximal $\epsilon$-disjoint set of points in $R$-balls $B(x,R)$, $x\in X$.

Brunnbauer and Hanke proved that $\mathbb Q$-macroscopically large manifolds are exactly
manifolds with infinite $\mathbb Q$-filling radius~\cite{BH} Proposition 2.8. That proof has a gap, since they used the locally finite homology.
Here we correct their proof and extend it to all rings using a corrected definition of the filling radius.
\begin{prop}\label{BH}
 Let $R$ be a ring with unit and $V$ be a complete $R$-oriented Riemannian $n$-manifold with bounded geometry. Then the following conditions are equivalent:

\rm{(1)}  $c_V[V]_R\ne0\in HX_n(V;R)$;

\rm{(2)}  $\operatorname{FillRad}_R(V)=\infty$.
\end{prop}
\begin{proof}
For every metric space $Y$ admitting a uniform open cover, the nerve construction gives a coarsening homomorphism
$$
c_Y:H_n^{mlf}(Y;R)\longrightarrow HX_n(Y;R).
$$

In particular, $V_r$ admits such covers, since it is coarsely equivalent to the proper metric space $V$.
Indeed, for a maximal 1-disjoint set of points $\{v_i\}$  in $V$, for $s>r$, we consider the cover of  $V_r$  by the sets
$U_i=B(v_i,s)\cap V_r$.
For sufficiently large $s$, these sets cover $V_r$. They have uniformly bounded diameters.

Furthermore, every bounded subset $A\subset V_r$ meets only finitely many $U_i$, since all corresponding centers $v_i$ belong to a bounded subset of the proper metric space $V$.

By increasing $s$ one obtains covers with arbitrarily large Lebesgue numbers.

The associated nerve projections are metrically proper when the nerves are equipped with suitable proper metrics, or one can establish directly that they send metrically locally finite chains to locally finite chains.

We therefore have the commutative diagram
$$
\begin{CD}
H_n^{lf}(V;G) @>>> H_n^{mlf}(V_r;G)\\
@Vc_{V}VV @Vc_{V_r}VV\\
HX_n(V;G) @>\cong>> HX_n(V_r;G)\\
\end{CD}
$$
If the fundamental class vanishes in the upper right group, it vanishes in the lower right group. Since the lower horizontal homomorphism is an isomorphism, we obtain
$c_V[V]_G=0$. Thus, finite filling radius implies macroscopic smallness.

For the converse argument, we refer to Brunnbauer–Hanke's proof of Proposition 2.8 in~\cite{BH}, where they use the nerve of a uniform cover and the linear extension into the Banach space; it works with metrically locally finite homology as well. The maps and the homotopy in that argument are metrically proper.

Furthermore, the proof does not use any special property of rational coefficients.
\end{proof}

Proposition~\ref{BH} with Proposition~\ref{md=filling} imply the following

\begin{cor}\label{Q-ess}
Every closed orientable manifold $M$ with $\mathbb Q$-macroscopically large universal cover is $\mathbb Q$-essential.
\end{cor}
\begin{proof}
By Proposition~\ref{md=filling} $M$ is $\mathbb Q$-macroscopically large.
It was proven in~\cite{BH} Theorem 1.3 that for every finitely presented group $\pi$ and $n$ there is a subgroup $H_n^{sm}(\pi,\mathbb Q)\subset H_n(B\pi;\mathbb Q)$
such that
$$
M\text{ is macroscopically small}
\iff
u_*[M]\in H_n^{sm}(\pi;\mathbb Q)
$$
where $u:M\to B\pi$ is a classifying map.
 Therefore, the image $u_*([M])\ne 0$ for any $\mathbb Q$-macroscopically large manifold.
\end{proof}
\begin{cor}\label{2 and 6}
Every $\mathbb Q$-hyperspherical $n$-manifold $V$ has infinite $\mathbb Q$-filling radius.
\end{cor}
\begin{proof}
By Proposition~\ref{HKRS} there is a map $f:V\to B$ with $f_*[V]\ne 0$ in $HX_n(B;\mathbb Q)$. The map $f_*$ factors through the coarsening homomorphism,
$c_V:H_n^{lf}(V;\mathbb Q)\to HX_n(V;\mathbb Q)$. Hence, $c_V([V])\ne 0$. By Proposition~\ref{BH} $V$ has infinite $\mathbb Q$-filling radius.
\end{proof}
This Corollary was proven first by Gromov~\cite{G4} and by Cai~\cite{Ca}.
Since in the definition of $\operatorname{FillRad}_R(V)$ that was used in~\cite{G4,Ca},  the filling radius is always zero if read literally, we proved this Corollary
instead of repairing their proofs.

We obtain the following
\begin{thm}\label{eq}
For the universal cover $\Wi M$ of a closed oriented $n$-manifold $M$ the following are equivalent: 

\rm{(a)}  $\Wi M$ is md-large;

\rm{(b)}  $\Wi M$ is $\mathbb Z$-macroscopically large;

\rm{(c)} $\operatorname{FillRad}_\mathbb Z(\Wi M)=\infty$.
\end{thm}
\begin{proof}
$(a) \Leftrightarrow (b)$.  This is Theorem 4.2 in~\cite{Dr3}.

$(b) \Rightarrow (c)$. Follows from Proposition~\ref{BH}.

$(c) \Rightarrow (a)$ is Proposition~\ref{Z-fill}.
\end{proof}

\

\subsection{Enlargeable manifolds}
A closed orientable $n$-manifold with fixed Riemannian metric is called {\em $\mathbb Z$-enlargeable}, if for every $\epsilon>0$ there is a cover $M'\to M$ and an
almost proper $\epsilon$-Lipschitz map
$f:M'\to S^n$ to the unit sphere with $deg f=1$.

A closed orientable $n$-manifold with fixed Riemannian metric is called {\em $\mathbb Q$-enlargeable}, if for every $\epsilon>0$ there is a cover $M'\to M$ and an almost proper $\epsilon$-Lipschitz map
$f:M'\to S^n$ to the unit sphere with $deg f\ne 0$.

Clearly, a manifold $M$ is $\mathbb Z$-enlargeable if it has a $\mathbb Z$-hyperspherical universal cover and it is $\mathbb Q$-enlargeable if it has a $\mathbb Q$-hyperspherical universal cover. Here we consider the metric on $M'$ lifted from $M$.

The class of universal covers of $\mathbb Z$-enlargeable manifolds will be denoted by $Enl(\mathbb Z)$ and the class of universal covers of $\mathbb Q$-enlargeable manifolds will be denoted by $Enl(\mathbb Q)$. We denote the class of manifolds with infinite
$G$-filling radius as $FR_\infty(G)$.

\

\begin{thm}\label{main}
For the universal covers of closed orientable manifolds, there are the following implications:
\[
\begin{tikzcd}
 \fbox{  Enl($\mathbb Z$)}\stackrel{(1)}\Leftarrow \hspace*{-40pt}&\fbox{HS($\mathbb Z$)} \stackrel{(2)}\Rightarrow \fbox{ $FR_\infty(\mathbb Z)$}\stackrel{(3)}\Leftrightarrow\fbox{ md-large}\stackrel{(4)}\Rightarrow
\fbox{ MD-large} \\  
\hspace*{20pt}\Downarrow &\hspace*{-130pt}\Downarrow \hspace*{50pt}(9)\Uparrow \hspace*{150pt} \Downarrow(10)\hspace*{-130pt}\\
 \fbox{  Enl($\mathbb Q$)}\stackrel{(5)}\Leftarrow\hspace*{-40pt} &\fbox{HS($\mathbb Q$)} \stackrel{(6)}\Rightarrow \fbox{ $FR_\infty(\mathbb Q)$}\stackrel{(7)}\Rightarrow\fbox{$\mathbb Q$-essential}\stackrel{(8)}\Rightarrow 
\fbox{essential} \\  
\end{tikzcd}
\]
\end{thm}
\begin{proof}
Implication (6) is Corollary~\ref{2 and 6}. Proposition~\ref{coefficients} implies (9). Implications (9) and (6) yield (2).

The equivalence (3) comes from Theorem~\ref{eq}.
Implication (7) follows from Corollary~\ref{Q-ess} and Proposition~\ref{BH}

Since a lift to the universal covers of a Lipschitz map $u:M\to B\pi$ is Lipschitz, for inessential manifolds we have $\dim_{MC}\Wi M<n$. Thus,  the implication (10) holds.

All other implications are straightforward.
\end{proof}
\subsection{Which implications are strict?}
In Theorem~\ref{main}, the implications (8) and (10) are strict for obvious reasons:
The odd-dimensional real projective space is essential but neither $\mathbb Q$-essential nor MD-large.

\begin{table}[ht]
\centering
\renewcommand{\arraystretch}{1.5}
\begin{tabular}{|c|l|>{\raggedright\arraybackslash}p{5cm}|}
\hline
 & \textbf{Failed implication} & \textbf{Counterexample or reference} \\
\hline
(1) & $Enl(\mathbb Z)\Rightarrow HS(\mathbb Z)$
    & Symmetric products $SP^n(M_g)$, $1<n<g$~\cite{DDJ}. \\
\hline
(2) & $FR_\infty(\mathbb Z)\Rightarrow HS(\mathbb Z)$
    & Example in~\cite{Ma}. \\
\hline

(4) & $MD\text{-large}\Rightarrow md\text{-large}$
    & Examples in~\cite{Dr2}; also symmetric products
      $SP^n(M_g)$, $1<n<g$~\cite{DDJ}. \\
\hline
(5) & $Enl(\mathbb Q)\Rightarrow HS(\mathbb Q)$
    & Examples in~\cite{BH}; also symmetric products
      $SP^n(M_g)$, $1<n<g$~\cite{DDJ}. \\
\hline
(7) & $\mathbb Q\text{-essential}\Rightarrow
      FR_\infty(\mathbb Q)$
    & Examples in~\cite{Dr1},~\cite{Dr2}, Theorem 6.3. \\
\hline
(8) & $\text{essential}\Rightarrow
      \mathbb Q\text{-essential}$
    & Odd-dimensional real projective spaces
      $\mathbb RP^{2k+1}$, $k\geq 1$. \\
\hline
(9) & $FR_\infty(\mathbb Q)\Rightarrow
       FR_\infty(\mathbb Z)$
     & Example in~\cite{Ma}. \\
\hline
(10) & $\text{essential}\Rightarrow MD\text{-large}$
     & Odd-dimensional real projective spaces
       $\mathbb RP^{2k+1}$, $k\geq 1$. \\
\hline
\end{tabular}
\caption{Counterexamples to the reverse implications
in Theorem~\ref{main}.}
\label{tab:counterexamples}
\end{table}

We show that the implications (1), (2), (4), (5), (7), and (9) are strict:
For  (5), examples are presented in~\cite{BH} which should work for (1) as well. 
For (4), a counterexample was given in~\cite{Dr2}.

There is no implication between boxes $\mathbb Q$-essential and md-large in either direction.
Marcinkowski proved that there is no implication {\em md-large} $\Rightarrow$ $\mathbb Q$-essential~\cite{Ma}.
This implies that (2) is not reversible. Indeed, if (2) were reversible, we would get the chain of implications
$$
\text{\em md-large}\Rightarrow FR_\infty(\mathbb Z)\Rightarrow HS(\mathbb Z) \Rightarrow HS(\mathbb Q)\Rightarrow FR_\infty(\mathbb Q) \Rightarrow \mathbb Q\text{-essential.}
$$
Similarly, (9) is not reversible, since we would get
$$
\text{\em md-large}\Rightarrow FR_\infty(\mathbb Z)\Rightarrow  FR_\infty(\mathbb Q)\Rightarrow \mathbb Q\text{-essential}.
$$
 It was shown in~\cite{Dr1} (see also  Theorem 6.3 in~\cite{Dr2}), that
there is no implication $\mathbb Q$-essential $\Rightarrow$ md-large. 
Then (7) cannot be an equivalence.

It turns out~\cite{DDJ} that the symmetric products $SP^n(M_g)$  with $1<n<g$ are counterexamples for the inverse implications (1),(4), and (5).

We don't know if there are examples showing that the left two vertical arrows are strict implications. 
Reversing (6) is an open problem (see the remark after Proposition~ 2.6 in~\cite{BH}).

\section{Large manifolds as obstructions to PSC metric}

There are three theorems in which a certain largeness of the universal cover of a manifold prevents the existence of a positive-scalar-curvature metric on it.

\begin{thm}[Gromov–Lawson~\cite{GL1, GL3}] 
A closed spin $\mathbb Q$-enlargeable manifold cannot carry a PSC metric.
\end{thm}
The fact that a KO-inessential spin manifold is rationally inessential follows from the formula for the Chern character of the KO-fundamental class:
$
\operatorname{Ch}([M]_{KO})
=
\widehat A(M)\cap[M].
$
The top-dimensional component is the ordinary rational fundamental class.
Then we can reformulate the Rosenberg theorem from~\cite{R1} as follows
\begin{thm}[Rosenberg]
A closed spin $\mathbb Q$-essential manifold $M$ whose fundamental group satisfies the Strong Novikov conjecture
cannot carry a PSC metric.
\end{thm}

\begin{thm}[Gong-Yu~\cite{GY}]
A manifold $M$ with $\mathbb Q$-macroscopically large spin universal cover $\Wi M$  whose fundamental group $\Gamma$ has finite classifying space $B\Gamma$ and satisfies the Coarse Baum-Connes conjecture cannot carry a PSC metric.
\end{thm}
Since the Coarse Baum-Connes conjecture implies the Strong Novikov conjecture(see~\cite{Ro3}),  the equality $\mathbb Q$-macroscopically large=$FR_\infty(\mathbb Q)$~\cite{BH} and implication (7) (Corollary~\ref{Q-ess}) imply that this theorem for spin manifolds can be reduced to Rosenberg's theorem.

All the above theorems are based on the nonvanishing of the index of the Dirac operator for certain settings.  Thus, these theorems provide geometric interpretations of operator-algebraic obstructions, which are often difficult to compute.
Since even the famous Gromov-Lawson-Rosenberg conjecture~\cite{R2} has a counterexample~\cite{Sch}, the converses of the above theorems cannot be true. Here we consider the question of what kind of counterexamples we can get to these "geometric" obstructions to PSC.

Perhaps the first family of such examples comes from our paper~\cite{DDJ} 
\begin{thm}
The $n$-th symmetric product of  a surface of genus $g$ is a $2n$-manifold $SP^n(M_g)$ which, for $n<g$ and $n-g$ odd, is $\mathbb Q$-enlargeable and does not admit PSC.
\end{thm}

\section{Inessential but not strongly inessential manifolds}

Bolotov constructed an $n$-manifold  $M$, $n=4$, which is inessential but not strongly inessential such that $M$ is the total space of an $S^1$-bundle $p:M\to N$ which induces an isomorphism of fundamental groups.  We will call  such manifolds $M$ for all $n$ {\em Bolotov manifolds} with the base $N$.
We note the base of a Bolotov manifold is necessarily an essential manifold.
We recall that a Bolotov manifold with the fundamental group of the type $FP_3$~\cite{Br} has a spin universal cover~\cite{BD2}.

\

The standard reference on characteristic classes is~\cite{MS}.
\begin{prop}\label{Steenrod-spin}
For any spin closed orientable $n$-manifold $N$, the Steenrod square homomorphism $Sq^2:H^{n-2}(N;\Z_2)\to H^n(N;\Z_2)$ is trivial.
\end{prop}
\begin{proof}
Since $N$ is a spin  orientable manifold,  by Wu formula 
$$
\langle Sq^2x,[N]_2\rangle=\langle v_2(N)\smile x,[N]_2\rangle
$$
the map
$Sq^2:H^{n-2}(N;\Z_2)\to H^n(N;\Z_2)$
is given by the cup product with $v_2(N)=w_2(N)+w_1(N)^2=0$.
\end{proof}

\

 In this section we use the obstruction theory for an extension problem. In the case 
when the target space is simply connected, perhaps the best formulation of the obstruction theory is in terms of the Postnikov tower, which is presented in many textbooks, for example in~\cite{Ha, W}.

\begin{lemma}\label{obstruction}
Let $N$ be a closed spin $n$-manifold and  $p:M\to N$ be a principal $S^1$-bundle. Then for any odd degree map $q:N\to S^n$ 
the composition $f=qp:M\to S^n$ is not null-homotopic.
\end{lemma}
\begin{proof}
 It suffices to show that the map $q:N\to S^n$ does not extend to the mapping 
cone $C_p$ of $p$.  Assume that it can be extended by a map $\bar q:C_p\to S^n$.
Let $X_{n}\stackrel{g'}\leftarrow X_{n+1} \leftarrow\cdots$ be the Postnikov tower for $S^{n}$ with the projections $q_k:S^{n}\to X_k$.
Note that $X_{n}=K(\Z,n)$. 
We consider the commutative diagram generated by the $n+1$-st stage of the Postnikov tower for $S^n$
$$
\begin{CD}
S^n @>q_{n+1}>> X_{n+1} @>k'>> E'\\
@A\bar q AA @Vg'VV @VgVV\\
C_p @>\psi>> K(\Z,n) @>k_{n}>>K(\Z_2, n+2)\\
\end{CD}
$$
where the right square is the pull-back of the principal bundle $g$ with the fiber $K(\Z_2,n+1)$ and a contractible total space $E'$ and the left square is definition of $\psi=g'q_{n+1}\bar q$.
The map $k_{n}$ is the corresponding $k$-invariant of $S^{n}$. It represents the cohomology element 
$$Sq^2(\bar a)\in H^{n+2}(K(\Z,n);\Z_2)$$
where $a$ is a generator (the fundamental class) in $H^{n}(K(\Z,n))=\Z$ and $\bar a$ denotes its mod 2 reduction. 
 We note that the map $$k_{n}\psi:C_p\to K(\Z_2, n+2)$$ represents the image
$\psi^*(Sq^2\bar a)\in H^{n+2}(C_p;\Z_2)$. Since the map $$k_{n}\psi=gk'q_{n+1}\bar q$$ factors through a contractible space,  $\psi^*(Sq^2\bar a)=0$.
To get a contradiction we show that $\psi^*(Sq^2\bar a)\ne 0$.

 Let $\alpha=\psi^*(a)$, then $$\psi^*(Sq^2\bar a)=Sq^2(\psi^*(\bar a))=Sq^2\bar\alpha.$$ We show that $Sq^2\bar\alpha\ne 0$.
Let $E$ be the total space of the disk bundle associated with the circle bundle $p$. We note that $E$ is a manifold with boundary homotopy equivalent to $N$ and $\partial E=M$. Then  $H^*(E,\partial E)=\bar H^*(E/\partial E)=\bar H^*(C_p)$ for any coefficients. 
In view of the Thom isomorphism 
$$
H^{n-2}(N;\Z_2)\stackrel{\cup u}\longrightarrow H^{n}(E,\partial E;\Z_2)
$$
there is $x\in H^{n-2}(N;\Z_2)$ such that $x\cup u=\bar\alpha$ where $u\in H^2(E,\partial E;\Z_2)$ is the mod 2 Thom class. 
Since $N$ is spin, by Proposition~\ref{Steenrod-spin} $Sq^2 x=0$.

Let $a_0$ be the restriction of $a$ to $S^n\subset K(\Z,n)$ and let $\alpha_0=q^*(a_0)$. Since $deg(q)$ is odd, $\bar\alpha_0\ne 0$. Let $j:N\to C_p$ be the inclusion.
In view of the homotopy equivalence between $N$ and $E$ and the fact that $C_p=E/\partial E$ we may assume that the induced homomorphism $j^*$ coincides with
the homomorphism defined by the quotient map $E\to E/\partial E$.
Since $j^*(\bar\alpha)=\bar\alpha_0$, the naturality of the cup product
$$
\begin{CD}
H^n(E,\partial E;\Z_2)\times H^2(E,\partial E;\Z_2) @>\cup>> H^{n+2}(E,\partial E;\Z_2)\\
@Vj^*\times 1VV @V1VV\\
H^n(E;\Z_2)\times H^2(E,\partial E;\Z_2) @>\cup>> H^{n+2}(E,\partial E;\Z_2)\\
\end{CD}
$$
implies that $\bar\alpha_0\cup u=\bar\alpha\cup u$.

The orientability of $E$ and Thom's formula
$Sq^1(u)=w_1(E)\cup u$ imply that $Sq^1(u)=0$. We recall that $ Sq^2u=u\cup u$.
Then the Cartan formula for Steenrod squares implies
$$
Sq^2(\bar\alpha)=Sq^2(x\cup u)=Sq^2x\cup u+ Sq^1x\cup Sq^1u+x\cup Sq^2 u
$$
$$
=x\cup Sq^2 u=x\cup u\cup u=\bar\alpha\cup u=\bar\alpha_0\cup u\ne 0.
$$
\end{proof}
We call a map $f:X\to Y$ homotopically onto, if every map homotopic to $f$ is surjective.
\begin{cor}\label{not null}
For any odd degree map $g:N\to V$ of a closed spin $n$-manifold $N$ the composition $gp:M\to V$ is homotopically onto.
\end{cor}
\begin{proof}
We need to show that every homotopic to $gp$ map $h:M\to V$ is onto. Assume that a map $gp$ is homotopic to a map $h$ with $h(M)\subset V\setminus\{v_0\}$. Let $q_0:V\to S^n$ be a map of odd degree such that $q_0^{-1}q_0(v_0)=v_0$. Since the composition $q=q_0g:N\to S^n$ has odd degree, by Lemma~\ref{obstruction} the map $qp$ is not null-homotopic. On the other hand, $qp=q_0gp$ is homotopic to the map $q_0h:M\to S^n\setminus\{q_0(v_0)\}$ which is null-homotopic.
\end{proof}

\

\begin{prop}\label{iso}
Suppose that a map $e:N\to\C P^\infty$ induces an epimorphism of  the 2nd homotopy groups. Then the pull-back $p:M\to N$ of the universal $S^1$-bundle
$h:S^\infty\to\C P^\infty$ induces an isomorphism of the fundamental groups $$p_*:\pi_1(M)\to\pi_1(N).$$
\end{prop}
\begin{proof}
The commutative diagram of homotopy exact sequences for $p$ and $h$
$$
\begin{CD}
\pi_2(N) @>\partial>>\pi_1(S^1) @>>>\pi_1(M) @>p_*>>\pi_1(N) @>>> 0\\
@Vepi Ve_*V @V\cong VV @VVV @. @.\\
\pi_2(\C P^\infty) @>\cong>>\pi_1(S^1) @>>> 0@. @.\\
\end{CD}
$$
implies that $\partial$ is an epimorphism. Hence $p_*:\pi_1(M)\to\pi_1(N)$ is an isomorphism.
\end{proof}

\

\begin{thm}\label{main 2}
Let $\Gamma$ be a finitely presented group and let
$f:V\to B\Gamma^{(n+2)}$ be a map of a closed connected
spin $n$-manifold, $n\geq 4$, such that the image of the
homomorphism
$$
f^*:\pi_s^n(B\Gamma^{(n+2)})\to
\pi_s^n(V)=\mathbb Z
$$
is $k\mathbb Z$ for some odd integer $k$.
Then there exists a spin Bolotov $(n+1)$-manifold $M$
with $\pi_1(M)=\Gamma$.
\end{thm}

\begin{proof}
First, we show that $V$ and $f$ can be changed by
surgery so that the resulting map induces an
isomorphism of the fundamental groups.

We perform $0$-surgeries on $V$ to obtain a spin
manifold $V_1$ and a map
$f_1:V_1\to B\Gamma^{(n+2)}$ that induces an
epimorphism
$$
(f_1)_*:\pi_1(V_1)\to\Gamma.
$$
Since the kernel of $(f_1)_*$ is finitely normally
generated, we can kill it by $1$-surgeries.
By choosing appropriate framings for the surgeries,
we obtain a spin manifold $V_2$ and a map
$u:V_2\to B\Gamma^{(n+2)}$ that induces an
isomorphism of the fundamental groups.
Thus, $u$ is a classifying map for $V_2$.

We show that the image of the homomorphism
$$
u^*:\pi_s^n(B\Gamma^{(n+2)})\to
\pi_s^n(V_2)=\mathbb Z
$$
is also $k\mathbb Z$.
Let
$
\rho_X:\pi_s^n(X)\to H^n(X;\mathbb Z)
$
denote the natural homomorphism from stable
cohomotopy to ordinary cohomology.
We note that $\rho_X$ is an isomorphism for every
closed connected oriented $n$-manifold $X$.

Since the maps $f$ and $u$ are bordant over
$B\Gamma^{(n+2)}$, we have
$$
f_*([V])=u_*([V_2])
$$
in $H_n(B\Gamma^{(n+2)};\mathbb Z)$.

Hence, for every
$\beta\in\pi_s^n(B\Gamma^{(n+2)})$, we obtain
$$\langle\rho_V(f^*\beta),[V]\rangle
=\langle\rho_{B\Gamma^{(n+2)}}(\beta),
f_*([V])\rangle\\
=\langle\rho_{B\Gamma^{(n+2)}}(\beta),
u_*([V_2])\rangle\\
=\langle\rho_{V_2}(u^*\beta),[V_2]\rangle.$$
Consequently, under the canonical identifications
$$
\pi_s^n(V)=\mathbb Z=\pi_s^n(V_2),
$$
the images of $f^*$ and $u^*$ coincide.

By cellular approximation, we may assume that
$u(V_2)\subset B\Gamma^{(n)}$.

Let $N=(S^2\times S^{n-2})\#V_2$ and let
$\pi:N\to S^2$ be the composition of the collapsing
map
$$
(S^2\times S^{n-2})\#V_2\to S^2\times S^{n-2}
$$
with the projection onto the $S^2$ factor.
We consider the pullback diagram
$$
\begin{CD}
M @>>> S^3\\
@VpVV @VhVV\\
N @>\pi>> S^2,
\end{CD}
$$
where $h:S^3\to S^2$ is the Hopf fibration.

Thus, $p:M\to N$ is a principal $S^1$-bundle.
Since $\pi$ induces an epimorphism on the second
homotopy groups, by Proposition~\ref{iso} we obtain
that
$$
p_*:\pi_1(M)\to\pi_1(N)=\Gamma
$$
is an isomorphism.
The manifold $M$ is spin, since
$$
TM\cong p^*TN\oplus\varepsilon^1
$$
and $N$ is spin.
Let
$$
q:(S^2\times S^{n-2})\#V_2\to V_2
$$
be the collapsing map.
Since the maps $p$ and $q$ induce isomorphisms
of the fundamental groups, the composition
$$
u_M=uqp:M\to B\Gamma^{(n)}
$$
is a classifying map for the universal cover of $M$.

Let $\beta\in\pi_s^n(B\Gamma^{(n+2)})$ be such
that $u^*(\beta)=k\in\pi_s^n(V_2)=\mathbb Z$.
Let
$
j:B\Gamma^{(n)}\to B\Gamma^{(n+2)}
$
denote the inclusion.

Since the stabilization map
$
i:S^n\to\Omega^\infty\Sigma^\infty S^n
$
is a $(2n-1)$-equivalence, the class $j^*(\beta)$
can be represented by a map
$
\phi:B\Gamma^{(n)}\to S^n.
$
In particular, $\deg(\phi u)=k$.
Since $q$ has degree one, the map
$\phi uq:N\to S^n$ has odd degree.
By Lemma~\ref{obstruction}, the composition
$
g=\phi uqp:M\to S^n
$
is not null-homotopic.
Since $\dim M=n+1<2n-1$, the map
$
ig:M\to\Omega^\infty\Sigma^\infty S^n
$
is not null-homotopic either. Consequently,
$$
u_M^*j^*(\beta)=[ig]\ne 0
$$
in $\pi_s^n(M)$.

Since $\pi_s^n(B\Gamma^{(n-1)})=0$, the map
$ju_M$ cannot be deformed into $B\Gamma^{(n-1)}$
within $B\Gamma^{(n+2)}$.
By cellular approximation, any deformation of
$u_M$ into $B\Gamma^{(n-1)}$ in $B\Gamma$
could be performed within $B\Gamma^{(n+2)}$.
Thus, $M$ is not strongly inessential.

Since the classifying map $u_M$ lands in the
$n$-dimensional skeleton and $\dim M=n+1$,
the manifold $M$ is inessential.
\end{proof}
\begin{cor}\label{cor}
Let $\Gamma$ be a finitely presented group and let
$\alpha\in H_n(\Gamma;\mathbb Z)$, $n\geq 4$,
be a homology class that is not divisible by 2
and is realizable by a closed spin manifold.
Suppose that one of the following conditions holds:
\begin{enumerate}
\item $cd(\Gamma)=n$;
\item $B\Gamma$ is stably homotopy equivalent
to a wedge of spheres.
\end{enumerate}
Then there exists a spin Bolotov $(n+1)$-manifold
$M$ with $\pi_1(M)=\Gamma$.
\end{cor}

Condition (2) holds for abelian groups, RAAGs and many other groups~\cite{Dr4},~\cite{DH},\cite{HoRu}.
Also, the result of Corollary~\ref{cor}
holds for groups satisfying the property $(\ast)_m$, i.e., $B\Gamma$ is stably homotopy equivalent to a wedge of Moore spaces in the case of cyclic groups, provided
the projection of $\alpha$ onto the free summand in $H_n(\Gamma)$ is not 2-divisible. 
For examples of such groups, we refer to~\cite{DH},\cite{HoRu}.

\section{An obstruction for PSC metric}

The following is immediate.
\begin{prop}\label{bol obstruction}
A spin Bolotov manifold whose fundamental group satisfies the Strong Gromov Conjecture cannot admit a metric of positive scalar curvature.
\end{prop}
Thus a Bolotov spin manifold with the fundamental group RAAG does not admit a PSC metric~\cite{DH}.
\begin{cor}\label{approach}
Suppose that the fundamental group of a spin Bolotov manifold $p:M\to N$ satisfies the Strong Gromov Conjecture. Then its base $N$ cannot carry a metric of positive scalar curvature.
\end{cor}
\begin{proof}
Suppose that $N$ admits a PSC metric.  By O'Neill's formulas~\cite{O},\cite{Be} the total space $M$ admits a PSC metric obtained by shrinking the circle fibers. This contradicts Proposition~\ref{bol obstruction}. 
\end{proof}

Since $N$ is essential, the only interesting case of this corollary could be when the base is totally non-spin.
\begin{question}\label{non-spin}
Does there exist a spin Bolotov manifold with a non-spin base?
\end{question}
We note that in that case the base must be a $Spin^c$ manifold.
Indeed,
$w_2(M)=p^*w_2(N)=0$.
The mod-2 Gysin sequence gives
$
\ker\left(
p^*:H^2(N;\mathbb Z_2)
\to H^2(M;\mathbb Z_2)
\right)
=\mathbb Z_2
\langle\bar e\rangle$,
where $e\in H^2(N;\mathbb Z)$ is the Euler class of the bundle.
Consequently,
$
w_2(N)=\bar e
$ has an integral lifting.
Hence $N$ is $Spin^{c}$.

\begin{lemma}\label{2-obstruction}
Suppose that a closed spin inessential $n$-manifold $M$, $n>4$, with the fundamental group $\Gamma=\pi_1(M)$  has a classifying map 
$u: M\to B\Gamma^{(n-1)}$ that takes the $KO$-fundamental class $[M]_{KO}$ to zero in $KO_n(B\Gamma^{(n-1)})$. 
 Then $M$ is strongly inessential.
\end{lemma}
\begin{proof}
Lemma 3.1 in~\cite{DH} states that under the above hypothesis the manifold $M$ is strongly inessential if the condition $u_*([M]_{KO})=0$ is replaced by $j_*u_*([M]_{ko}) = 0$ where $j :
B\Gamma^{(n)}\to B\Gamma^{(n)}/B\Gamma^{(n-2)}$ is the quotient map. Since the natural transformation $ko_n(\vee S^{(n-1)})\to KO_n(\vee S^{(n-1)})$ is an isomorphism, and it takes $[M]_{ko}$ to $[M]_{KO}$  we obtain that $j'_*u_*([M]_{ko})=0$
in $ko_n(B\Gamma^{(n-1)}/B\Gamma^{(n-2)})$ where $j' :
B\Gamma^{(n-1)}\to B\Gamma^{(n-1)}/B\Gamma^{(n-2)}=\vee S^{n-1}$ is the quotient map.  Hence $j_*u_*([M]_{ko}) = 0$. 

Thus the condition of the lemma implies the condition of Lemma 3.1 of~\cite{DH}.
\end{proof}

\

Below we investigate the case when $N=\C P^n\# W$ where $W$ is an aspherical manifold.

\begin{prop}\label{bol obstruction2}
A spin Bolotov manifold $M$ with the base $N=\C P^n\# W$ where $W$ is an aspherical manifold whose fundamental group satisfies the Strong Novikov Conjecture, cannot admit a metric of positive scalar curvature.
\end{prop}
\begin{proof}
Note that $B\Gamma^{(2n)}=W$ in that case. If $M$ has a PSC metric, by Rosenberg's theorem it is $KO$-inessential. By Lemma~\ref{2-obstruction} $M$ is strongly inessential,
which contradicts being Bolotov.
\end{proof}

\

\begin{question}\label{Q}
 Is the map $f=gp:M\to W$ homotopically onto?
\end{question}

If $f$ is homotopically onto, then $M$ is not strongly inessential. Then Corollary~\ref{approach} would imply in particular that $N=\C P^n\# T^{2n}$ does not admit a PSC metric.

We note when $n$ is odd, the manifold $N=\C P^n\# T^{2n}$ is spin. By Corollary~\ref{not null} $f:M\to T^{2n}$ is homotopically onto and hence $N$ cannot have a PSC metric.
This fact is well known~\cite{GL1}, and it follows from the fact that the universal cover $\Wi N$ is hypereuclidean.

\subsection{Answer to the Question~\ref{Q}}

Let $h:S^{2n+1}\to\C P^n$ be the $S^1$-bundle and let $q:\C P^n\to\C P^n/\C P^{n-1}=S^{2n}$ be the quotient map.

\begin{prop}\label{CP}
The map $f=qh:S^{2n+1}\to\C P^n/\C P^{n-1}=S^{2n}$ is null-homotopic if and only if $n$ is even.
\end{prop}
\begin{proof}

For \(n\ge2\), this follows from the Steenrod-square detection of the attaching map of the top cell in
\[
\mathbb CP^{n+1}/\mathbb CP^{n-1}.
\]

Indeed,
\[
\mathbb CP^{n+1}/\mathbb CP^{n-1}
=
S^{2n}\cup_{qh}e^{2n+2}.
\]

Since
\[
\pi_{2n+1}(S^{2n})\cong\mathbb Z_2,
\]

the attaching map is nontrivial precisely when \(Sq^2\) on the bottom-dimensional generator is nonzero.

Writing \(x\in H^2(\mathbb CP^{n+1};\mathbb Z_2)\) for the standard generator, we have
\[
Sq^2(x^n)=nx^{n+1}.
\]

Thus,
\[
qh=
\begin{cases}
0,&n\text{ even},\\
\eta,&n\text{ odd},\ n\ge2.
\end{cases}
\]

For \(n=1\), the composition is the classical Hopf map and is nontrivial.
\end{proof}
\begin{cor}\label{cohomotopy}
For even $n$ the induced homomorphism of the stable cohomotopy groups $h^*:\pi^{2n}_s(\C P^n)\to \pi^{2n}_s(S^{2n+1})$ is trivial.
\end{cor}
\begin{proof}
The group $\pi^{2n}_s(\C P^n)=[\C P^n, S^{2n}]=\Z$ is generated by the map $q:\C P^n\to\C P^n/\C P^{n-1}=S^{2n}$.
\end{proof}
\begin{cor}
Let $N=\C P^n\# W$ be the connected sum with projections onto the summands $q_1:N\to \C P^n$ and $q_2:N\to W$. Let $p:M\to N$ be the pull-back of the Hopf bundle $h:S^{2n+1}\to\C P^n$ with respect to $q_1$ and let $g:W\to S^{2n}$ be any map. Then $gq_2p:M\to S^{2n}$ is null-homotopic for even $n$.
\end{cor}
\begin{proof}
Note that the map $gq_2:N\to S^{2n}$ is homotopic to a map $q'qq_1$ where $q:\C P^n\to\C P^n/\C P^{n-1}$ is the quotient map and $q':S^{2n}\to S^{2n}$ has degree $deg (g)$.
The commutative diagram
$$
\begin{CD}
M @>q_1'>> S^{2n+1}\\
@VpVV @VhVV\\
N@>q_1>>\C P^n @>q>> S^{2n}@>q'>>S^{2n}\\
\end{CD}
$$
implies that  $q'qq_1p=q'qhq_1'$ which is null-homotopic when $n$ is even.
\end{proof}

\

Let $B\subset\C P^n$ be a $2n$-ball. Let $V=\C P^n\setminus\Int B$, $X=h^{-1}(V)$, $\bar h:\partial X\to\partial V$ be the restriction of $h$ to $\partial X$, and $p:X\to V$ be the restriction $p=h|_X$.
\begin{prop}\label{retract}
For even $n$ there is an extension $r:X\to\partial V$ of $\bar h$.
\end{prop}
\begin{proof}
In the commutative diagram 
$$
\begin{CD}
X @>\subset >> S^{2n+1} @<\sim<< S^{2n+1}\\
@VqVV @VVV @Vk VV\\
X/\partial X @>=>> S^{2n+1}/h^{-1}(B) @<\sim<< S^{2n+1}/S^1\\
@Vp'VV @VVV @Vh'VV\\
V/\partial V @>=>> \C P^n/B @<\sim<<\C P^n\\
\end{CD}
$$
all but the top left horizontal arrows are homotopy equivalences. We note that collapsing of $B$ generates all left horizontal arrows and
the maps $p=p'q$ and $h=h'k$ factor through the maps $p'$ and $h'$. The two lower squares define the commutative diagram for the stable cohomotopy groups
$$
\begin{CD}
\pi^{2n}_s(X/\partial X) @>\cong>>\pi^{2n}_s(S^{2n+1}/S^1)\\
@A(p')^*AA @A(h')^*AA\\
\pi^{2n}_s(V,\partial V) @>\cong>>\pi^{2n}_s(\C P^n).\\
\end{CD}
$$
Since the quotient space $S^{2n+1}/S^1$ is homotopy equivalent to $S^{2n+1}\vee S^2$ and the map $h:S^{2n+1}\to\C P^n$ up to homotopy factors through the embedding $S^{2n+1}\to S^{2n+1}\vee S^2$, by Corollary~\ref{cohomotopy} we obtain that $(h')^*$ is zero homomorphism. Hence, so is $(p')^*$.
The exact sequences of pairs $(V,\partial V)$ and $(X,\partial X)$ define the following commutative diagram
$$
\begin{CD}
\pi^{2n}_s(X/\partial X) @<\delta<<\pi^{2n-1}_s(\partial X) @<j^*<<\pi^{2n-1}_s(X)\\
@A0AA @A\bar h^*AA @.\\
\pi^{2n}_s(V/\partial V) @<<<\pi^{2n-1}_s(\partial V) @.\\
\end{CD}
$$
where $\bar h=h|_{\partial X}$ and $j:\partial X\to X$ is the inclusion. We can take the identity map $1:\partial V\to S^{2n-1}$ to be a generator of $\pi^{2n-1}_s(\partial V)$. Since $\delta \bar h^*(1)=0$,
we obtain $\bar h^*(1)=j^*(a)$ for some $a\in \pi^{2n-1}_s(X)$. We may regard $a$ represented by a map $\alpha:X\to \Omega^\infty\Sigma^\infty(S^{2n-1})$. Since $X$ is homotopy equivalent to $S^{2n-1}$, we may assume that the map $\alpha$ lands in $S^{2n-1}$.  Since $\bar h^*(1)=j^*(a)$, the restriction of $\alpha$ to $\partial X$ is homotopic to $\bar h$. By the Homotopy Extension Theorem there is a map $r:X\to\partial V$ which coincides with $\bar h$ on $\partial X\cong S^{2n-1}\times S^1$.
\end{proof}

\begin{cor}
Let $p:M\to N=\C P^n\#W$ be the pull-back with respect to the collapsing map $e:N\to\C P^n$. Then for even $n$ the map $qp:M\to W$ is not homotopically onto where $q:N\to W$ is the collapsing map.
\end{cor}
\begin{proof}
Let $B\subset W$ be the ball whose boundary $S$ is the connecting sphere in the connecting sum.
By Proposition~\ref{retract} there is a map $r:X\to S$ that agrees with $p$ on $\partial X$.
The map $r$ is homotopic in $B$ relative to $\partial X$ to $qp|_X$. Hence the map $qp$ is homotopic to a map
$$r\cup p|_{p^{-1}(W\setminus B)}:M\to W\setminus Int(B).$$
\end{proof}
Thus, the answer to Question~\ref{Q} is negative.

\section{Tool Use}
AI was used for grammar and for creating Table 1.


\begin{thebibliography}{CJY}




\bibitem{Ba}
I. Babenko, {\em Asymptotic invariants of smooth manifolds.} Russian Acad. Sci.
Izv. Math. 41 (1993), 1 -38.


\bibitem{Be} Arthur L. Besse. Einstein manifolds, volume 10 of Ergebnisse der Mathematik
und ihrer Grenzgebiete (3) [Results in Mathematics and Related Areas (3)].
Springer-Verlag, Berlin, 1987.




\bibitem{Bo2}
D. Bolotov, {\em Gromov's macroscopic dimension conjecture}, Algebraic \& Geometric Topology, 6 (2006), 1669-1676.


\bibitem{BD1}
    D. Bolotov, A. Dranishnikov
\newblock {\em   On Gromov's scalar curvature conjecture, }
\newblock {Proc. AMS
 138 (2010), no 4,  1517 - 1524.}

\bibitem{BD2}
    D. Bolotov, A. Dranishnikov
\newblock {\em   On Gromov's conjecture for totally non-spin manifolds, }
\newblock {Journal of Topology and Analysis Vol.8, No.4 (2016) 571-587.}

\bibitem{Br} K. Brown, {\em Cohomology of groups}, Springer 1982.


\bibitem{BH} M. Brunnbauer, B. Hanke, {\em  Large and small group homology}, J. Topol. 3 (2010) no 2, 463-486.

\bibitem{Ca} M. Cai, {\em On Gromov's Large Riemannian Manifolds}, Geom. Dedicata 50 (1994), 37-45.


\bibitem{Dr0} A. Dranishnikov, {\em Macroscopic dimension and essential manifolds}, Proceedings of the Steklov Institute of Mathematics, 2011, Vol. 273,  35-47.

\bibitem{Dr1} A. Dranishnikov, On macroscopic dimension of rationally essential manifolds, Geom.
Topol. 15 (2011) 1107-1124.

\bibitem{Dr2} A. Dranishnikov,
{\em On Macroscopic dimension of universal coverings of closed manifolds}, Trans. Moscow Math. Soc. 2013, 229-244.

\bibitem{Dr3} A. Dranishnikov,
{\em On Gromov's positive scalar curvature conjecture for duality groups}, Journal of Topology and Analysis, Vol. 6, No. 3 (2014) 397-419.

\bibitem{Dr4} A. Dranishnikov, \emph{Positive scalar curvature, macroscopic dimension, and inessential manifolds }, in Perspectives in Scalar Curvature vol. 2, Ch 7. (2023), 231-248.

\bibitem{DDJ} L. Di Cerbo, A. Dranishnikov, E. Jauhari, {\em Curvature, macroscopic dimensions, and symmetric products of surfaces} Preprint (2025), arXiv:2503.01779.


\bibitem{DH} A. Dranishnikov, S. Howladar, {\em On Gromov's conjecture for right-angled Artin groups} Contemp. Math., 812
American Mathematical Society, [Providence], RI, 2025, 173-189.

\bibitem{GY} G. Gong and G. Yu, Volume growth and positive scalar curvature, Geom. Funct. Anal. 10 (2000) 821-828.

\bibitem{G1} M. Gromov  {\em Filling Riemannian manifolds}. J. Differential Geom. 18 (1983), no. 1, 1-147.

\bibitem{G2}
 M. Gromov
 \newblock {Positive curvature, macroscopic dimension, spectral gaps and higher signatures},
\newblock {Functional analysis on the eve of the 21st century. Vol. II, Birkhauser, Boston,
MA, (1996).}

\bibitem{G3}
M. Gromov, Metric structures for Riemannian and non-Riemannian spaces, Progress
in Math. 152, Birkhauser, Boston (1999).

\bibitem{G4} M. Gromov, Large Riemannian manifolds, in Curvature and topology of Riemannian manifolds, Lecture Notes Math. 1201 (1986), 108-121, Springer-Verlag.

\bibitem{GL1}
M. Gromov, H.B. Lawson,
 \newblock {Spin and Scalar Curvature in the Presence of a Fundamental Group. I},
 \newblock {The Annals of Mathematics, Second Series {\bf 111} No. 2  (1980), 209-230.}




 \bibitem{GL3}
 M. Gromov, H.B. Lawson,
 \newblock {Positive scalar curvature and the Dirac operator on
 complete Riemannian manifolds},
 \newblock {Publ. Math. I.H.E.S. {\bf 58}  (1983), 295-408.}

\bibitem{HKRS} B. Hanke, D. Kotchick, J. Roe and T. Schick, Coarse topology, enlargeability, and essentialness, Ann. Sci. Ecole Norm. Sup. 41 (2008), 471-493.

\bibitem{Ha} A. Hatcher, {\it Algebraic Topology}, Cambridge University Press, Cambridge (2002).


\bibitem{HR} N. Higson and J. Roe, “On the coarse Baum-Connes conjecture,” in Novikov Conjectures, Index Theorems and Rigidity, Vol. 2, London Mathematical Society Lecture Note Series 227, Cambridge University Press, 1995, pp. 227-254.

\bibitem{HoRu}  S. Howladar and L. Ruffoni, {\em Moore spaces, polyhedral products, and positive scalar curvature}, Preprint (2026), arXiv:2611.29073.

\bibitem{JS} M. Joachim, T. Schick, “Positive and negative results concerning the
Gromov-Lawson-Rosenberg conjecture”, in: Pedersen, E. et.al. (eds.), Geometry and
topology: Aarhus (1998), 213–226, Contemp. Math., 258, Amer. Math. Soc., Providence, RI, 2000

\bibitem{LM} H. B. Lawson, Jr. and Marie-Louise Michelsohn. {\em Spin geometry}, vol. 38
of Princeton Mathematical Series. Princeton University Press, Princeton, NJ,
1989.

\bibitem {Li} A. Lichnerowicz, {\em Spineurs harmoniques.} C. R. Acad. Sci. Paris, (1963) 257: 7–9.

\bibitem{Ma} M. Marcinkowski, {\em Gromov positive scalar curvature conjecture and rationally inessential macroscopically large manifolds}
Journal of Topology, v. 9, issue 1 (2016), 105-116.

\bibitem{MS} J. Milnor and J. D. Stasheff, Characteristic Classes, Annals of Mathematics Studies, No. 76, Princeton University Press, 1974.

\bibitem{NY} P. Nowak and G. Yu, Large Scale Geometry, European Math. Soc., 2012.


\bibitem{O} B. O'Neill, The fundamental equations of a submersion, Michigan Math. J. 13 (1966), 459–469.


\bibitem{Ro2} J. Roe, Coarse Cohomology and Index Theory on Complete Riemannian Manifolds, Memoirs of AMS, Vol. 497  (1993).

\bibitem{Ro3} J. Roe, Index theory, coarse geometry, and topology of manifolds, CBMS series 90, Amer. Math. Soc. 1995.

\bibitem{Ro4} J. Roe, Lectures on Coarse Geometry, University Lecture Series, Vol. 31, Amer. Math.
Soc., 2003.


\bibitem{R1}
J. Rosenberg,
{\em C*-algebras, positive scalar curvature, and the Novikov conjecture.}
Publications Mathématiques de l'IHÉS, 58 (1983), p. 197-212.

\bibitem{R2}
J. Rosenberg, {\em Manifolds of positive scalar curvature: a progress report}, Surv.Differ. Geom., 11, International Press, Somerville, MA, 2007, 259-294.


\bibitem{Sch} Thomas Schick, {\em A counterexample to the (unstable) Gromov-Lawson-Rosenberg conjecture, }Topology 37 (1998), no. 6, 1165-1168.

\bibitem{Schr}Erwin Schrodinger. {\em Diracsches Elektron im Schwerefeld. I}. Sitzungsber. Preuß.
Akad. Wiss., Phys.-Math. Kl., (1932):105–128.


\bibitem{SY2} R. Schoen and S. T. Yau, {\em On the structure of manifolds with positive scalar curvature,}
Manuscripta Math. 28 (1979), no. 1-3, 159-183.

\bibitem{W} G. W. Whitehead, Elements of Homotopy Theory, Graduate Texts in Mathematics, Vol. 61, Springer-Verlag, 1978.



.

\end{thebibliography}
\end{document}